\documentclass[11pt]{amsart}

\usepackage{hyperref}
\usepackage{amsmath,amssymb}
\usepackage{amsthm}
\usepackage{xcolor}
\usepackage{tikz}
\usepackage{tikz-cd}
\usepackage[margin=1in]{geometry}
\usepackage{cancel}
\usepackage{stmaryrd}
\usepackage{enumerate}
\usepackage[normalem]{ulem}

\def\cQ{{\mathcal Q}}

\def\F{\mathbb{F}}
\DeclareMathOperator{\Tr}{Tr}
\DeclareMathOperator{\tr}{tr}

\DeclareMathOperator{\fchar}{char}

\newcommand{\legsym}[2]{\genfrac{(}{)}{}{}{#1}{#2}}

\newtheorem{theorem}{Theorem}[section]
\newtheorem{definition}[theorem]{Definition}
\newtheorem{prop}[theorem]{Proposition}
\newtheorem{lemma}[theorem]{Lemma}
\newtheorem{corollary}[theorem]{Corollary}
\newtheorem{remark}[theorem]{Remark}

\title{
Symmetric transformations of inner product spaces
    }
\author{\'Arp\'ad T\'oth and Gergely Z\'abr\'adi}
\date{\today}
\address{HUN-REN Alfréd Rényi Institute of Mathematics, POB 127, Budapest H-1364, Hungary}
\address{Eötvös Loránd University, Institute of Mathematics, Pázmány Péter sétány 1/C, Budapest H-1117, Hungary}
\email{toth.arpad@renyi.hu, gergely.zabradi@ttk.elte.hu}

\begin{document}

\begin{abstract}
 We  determine the orbits of the action of the orthogonal group \(O_n(\F_q)\) on symmetric matrices over a finite field of odd characteristic. In the spirit of \cite[Chapter E]{Seminar} we give a full description of the orbits and enumerate their sizes. In the special case of symmetric nilpotent matrices our classification is also valid over any not necessarily finite field of characteristic different from $2$.
\end{abstract}

\maketitle


\section{Introduction}


The purpose of this paper is to give an explicit description over a finite field of the orbits of the orthogonal group \(O(n)\) acting on \(n\times n\) symmetric matrices in the usual way via 
\[
X\mapsto g^tXg.
\]
It is natural, and unavoidable to look at the slightly more general problem of classifying symmetric linear transformations up to isometry of a finite dimensional vector space equipped with an inner product \(B\). Here both symmetric and isometry are with respect to \(B\). Ultimately this leads to the question of classification of symmetric unipotent, equivalently nilpotent, transformations. The result over finite fields then extends and refines the results of \cite{BGS} where symmetric nilpotent matrices are investigated from a purely enumerative point of view. Note also that the  complementary problem of \(O(n)\)-orbits of skew-symmetric nilpotent matrices is well-studied due to its close relation to representation theory \cite{liebeck-unipotent}. Our approach is different from both \cite{BGS} and \cite{liebeck-unipotent} and is comparable to Milnor's paper \cite{Milnor} where the problem of orthogonal conjugacy classes of unipotent isometries is solved.\footnote{Isometries of quadratic spaces have now a full theory over much more general fields (e.g. global fields), see \cite{Bayer1,Bayer2} and the references in them.}
 
Our primary interest in this lies in applications to the exponential sum \(\sum_{X =X^t}^* e(\tr AX+BX^{-1})\) arising in the theory of Siegel modular forms. This will be reported elsewhere  \cite{MT} since the line of reasoning needed for that task is very different in nature from the algebraic and combinatorial arguments presented here.



\subsection{Notation and main results.} 
To state our theorems it will be necessary to deal with a general quadratic form \(Q\) on a finite dimensional vector space \(V\) over a finite field \(\F_q\). A general reference is \cite[Ch. 11]{Taylor}. If the characteristic \(p\neq 2\), such a quadratic form determines a bilinear form \(B_Q(x,y)\) such that \(Q(x)=B_Q(x,x)\). A linear transformation \(T\) is 
\( Q \)-symmetric if \(B_Q(Tx,y)=B_Q(x,Ty)\). 
In the simplest case of \(V=\F_q^n\) these may be associated with a symmetric matrix \(Q\in M_n(\F_q)\), when the associated bilinear form is \(Q(x,y)=x^tQy\), and \(T\) is \(Q\)-symmetric if and only if \(T^tQ=QT\). 

Our first result concerns the possible characteristic polynomials of symmetric matrices. This is analogous to Milnor's \cite[Lemma 1.2]{Milnor}. The difficulty in our case lies in the non-uniqueness of the classes of symmetric forms \(Q\) as opposed to the hermitian forms appearing in \cite{Milnor}.
\begin{prop}\label{thm:lang-steinberg}
Let \(\F_q\) be a finite field, \(\fchar\F_q=p\neq 2\) and let \(V\) be an \(n\)-dimensional vector space over \(\F_q\) and \(Q\) a nondegenerate quadratic form on \(V\). If \(f(t)\in \F_q[t]\) is a monic polynomial of degree $n$ then there exists a \(Q\)-symmetric linear transformation \(T\) whose characteristic polynomial is \(f(t)\).
\end{prop}


If \(f=\prod f_j^{e_j}\) where the \(f_j\) are irreducible then the generalized eigen-spaces \( V_j \) associated to the \(f_j\) are orthogonal to each other. In particular, the restriction $Q_j$ of $Q$ to $V_j$ is nondegenerate. Over the finite field $\F_q$ for each dimension there are two different nondegenerate quadratic forms up to equivalence which are distinguished by the class of $\det Q_j$ in $\F_q^*/(\F_q^*)^2$. We denote this invariant by \[
\legsym{Q}{\F_q} = \begin{cases}
    1 & \text{ if } \det Q \in (\F_q^*)^2
\\
-1 & \text{ if }\det Q \in \F_q^*\setminus (\F_q^*)^2
\end{cases}.
\]
\begin{definition}\label{def:eps_j}
Given a quadratic form \(Q\) on \(V=\F_q^n\) and an orthogonal decomposition \(V=\oplus_{j} V_j\) we let \(\varepsilon_j=\legsym{ Q_j}{\F_q}\) where \(Q_j\) is the restriction of \(Q\) to \(V_j\). 
\end{definition}

Therefore the primary decomposition of the characteristic polynomial leads to a labeled orthogonal primary decomposition, to which we associate a labeled partition \((\lambda,\varepsilon)\), with \(\lambda = [n_1,...,n_k]\), \(\dim V_j=n_j\) and \(\varepsilon\) the associated labeling. 
Different labelings lead to decompositions that are not conjugate by \(O_n(\F_q)\). 
\begin{definition}
For a sign $\varepsilon\in \{\pm 1\}$ we denote the order of orthogonal group corresponding to the quadratic form $Q$ on $\F_q^n$ with sign $\varepsilon=\legsym{  Q}{\F_q}$ by $\omega^\varepsilon_n(q)$. 
\end{definition}
While the groups are merely conjugate their order is well defined. For even \(n\) we have
\[
\omega_{2m}^\pm(q) = 2q^{m(m-1)}\prod _{i=1}^{m-1}\left(q^{2i}-1\right)\times 
\begin{cases}
    \left(q^{m} \mp \legsym{-1}{\F_q}\right)  & \text{ if } m \equiv 1 \mod 2 \\
    \left(q^{m}\mp 1  \right) & \text{ if } m \equiv 0 \mod 2 
\end{cases}.
\]
While for odd \(n\) there is only one isomorphism class of orthogonal groups of order
\[
\omega_{2m+1}^\pm(q) = 2q^{m^{2}}\prod _{i=1}^{m}\left(q^{2i}-1\right).
\]
See for example \cite{Taylor,Wilson}.
We then have the following.

\begin{prop}\label{thm:orth-decomp}
Let \(\F_q\) be a finite field, \(\fchar\F_q=p\neq 2\) and let \(V\) be an \(n\)-dimensional vector space over \(\F_q\) and \(Q\) a nondegenerate quadratic form on \(V\). Given a partition   \(\lambda =[n_1,...n_k]\) of \(n\) with a labeling \(\epsilon:\{1,...,k\}\to \pm 1\) that satisfies
\(\prod \epsilon(j)=\varepsilon=\legsym{  Q}{\F_q}\)
 the number of ordered orthogonal decompositions of \((V,Q)\) that match the labeled partition is 
 \[
 N(\lambda,\epsilon)=\frac{\omega^\varepsilon_n(q)}{\prod_{j=1}^k\omega_{n_j}^{\epsilon(j)}(q)}.
 \]    
\end{prop}

To continue we need to understand the possible secondary partitions associated to a \(Q\)-symmetric linear transformation given by the Jordan block structure of its primary parts. 
It is clear from the above that the main task is to handle the case when \(X\) is an \(n_j\times n_j\)  \(Q_j\)-symmetric matrix for some \(Q_j\) and the characteristic polynomial of \(X\) is the power of an irreducible polynomial \(f_j\in \F_q[t]\). Since we will work with one \(f_j\) at a time for ease of notation we will drop the index \(j\). 

We must necessarily have that \(d|n\) where \(d =\deg f\) and \(X\) may be represented by an \((n/d)\times (n/d)\) matrix \(\hat{X}\) over \(\F_{q^{d}}\) by Hensel's lemma. Hence the matrix \(\hat{X}\) has a single eigenvalue in \(\F_{q^{d}}\) and subtracting a scalar matrix we may assume without loss of generality that this unique eigenvalue is \(0\), ie.\ \(\hat{X}\) is nilpotent. Assume that the Jordan blocks of \(\hat{X}\) are given by the partition \([e_1^{m_1},...,e_l^{m_l}]\), (\(\sum_{k=1}^l m_ke_k=n/d\) and $e_1>\dots>e_l$).


For a fixed block size \(e_k\) take generators \(v_1,...v_{m_k}\). By this we mean that the vectors \(\{\hat{X}^iv_j\mid 0\leq i\leq e_k-1,1\leq j\leq m_k\}\) form a basis of the subspace of \(\F_{q^{d}}^{n/d}\) corresponding to the $m_k$ Jordan blocks of $\hat{X}$ of size $e_k$. The sign \( \legsym{\bar{Q}_k}{\F_{q^d}}\) of the quadratic form defined by \((\bar{Q}_k)_{ij}=Q(v_i,\hat{X}^{{e_k}-1}v_j)\) is independent of the above choice (see Remark \ref{rem:cosocle} and Lemma \ref{lem:B_j_well_defined} below).
This leads to the following
\begin{definition}
Let \(\delta_k = \legsym{\bar{Q}_k}{\F_{q^d}}\). We will call the map \(\delta: \{1,\dots,l\}\to \{\pm1\}\), \(\delta=(\delta_1,...,\delta_l)\) the secondary labeling (of the secondary partition).  
\end{definition}

\begin{remark}
Note that the primary labeling attaches a sign to each part in the primary partition: the integers to which we attach a sign may not be distinct. However, for the secondary labeling we first collect the parts of the same size and attach just one sign to the $m_k$ blocks of size $e_k$ for each $1\leq k\leq l$.
\end{remark}
Given now a secondary labeling \((\delta_1,\dots\delta_l)\), we call it \(Q\)-admissible if
\[
\left(\frac{Q}{\F_{q}}\right)=\prod_{k=1}^l\left(\left(\frac{(-1)^{m_ke_k(e_k-1)/2}}{\F_{q^d}}\right)(-1)^{m_ke_k(d+1)}\delta_k^{e_k}\right)\ .
\]

\begin{theorem}\label{thm:secondary}
\begin{enumerate}
    \item 
Given \(Q\) with sign $\varepsilon$, an irreducible polynomial \(f\) of degree \(d\), a secondary partition \(\lambda=[e_1^{m_1},...,e_l^{m_l}]\) with a labeling \( \delta=(\delta_1,...,\delta_l) \), a \(Q\)-symmetric matrix with the given Jordan block structure exists if and only if   \(\delta\) is \(Q\)-admissible.

\item Given a \(Q\)-admissible labeled partition \((\lambda,\delta)\) the number of \(Q\)-symmetric matrices with characteristic polynomial \(f^{n/d}\) that correspond to the given labeled partition is 
\[
\frac{\omega^\varepsilon_n(q)}{\prod_{j=1}^l\left(\omega^{\delta_j}_{m_j}(q^d)q^{d\frac{(e_j-1)m_j(m_j-1)}{2}}\prod_{i=j+1}^lq^{de_im_im_j}\right)}\ .
\]
\end{enumerate}
\end{theorem}

\subsection{Examples} To illustrate the above we only treat the case $Q=I$ whence $\varepsilon=+$ the other case being similar. For \(n=2\) we have the following orbits of \(Q\)-symmetric matrices.

\renewcommand{\arraystretch}{2.1}
\begin{table}[h]
    \centering
    \begin{tabular}{|c|c|c|c|c|}
\hline
Primary & Secondary & Representative & Orbit size & \# of such orbits\\
\hline   \hline 
  \([1^+,1^+]\)   & \([(1^1)^+]\) and \([(1^1)^+]\) &\(\left(\begin{smallmatrix}
         \lambda_1 & 0 \\ 0 & \lambda_2
     \end{smallmatrix} \right)\) \(\lambda_1\neq \lambda_2\) & \((q-\eta)/2\) & \(\binom{q}{2}\)\\
    \hline 
\([1^-,1^-]\) & \([(1^1)^-]\) and \([(1^1)^-]\) & 
    \(\left(\begin{smallmatrix}
         \lambda_1 a^2+\lambda_2b^2 & (\lambda_1-\lambda_2)ab\\ (\lambda_1-\lambda_2)ab & \lambda_2a^2+\lambda_1 b^2
     \end{smallmatrix} \right)\)
     & \((q-\eta)/2\) & \(\binom{q}{2}\)\\
    \hline 
\([2^+]\)  & \(d=1\), \([(1^2)^+]\) &\(\left(\begin{smallmatrix}
         \lambda_1 & 0 \\ 0 & \lambda_1
     \end{smallmatrix} \right)\)  & \(1\) & \(q\)\\   
\hline 
\([2^+]\)& \(d=2\), \([(1^1)^-]\) &\(\left(\begin{smallmatrix}
         x+ay & by \\ by & x-ay
     \end{smallmatrix} \right)\) & \(q-\eta\) &\(\binom{q}{2}\)\\
\hline 
\( [2^+]\)& \(d=1\), \([(2^1)^{\pm}]\) &\(\left(\begin{smallmatrix}
         \lambda_1+\mu  & \pm\mu i \\ \pm\mu i & \lambda_1-\mu 
     \end{smallmatrix} \right)\) & \(q-\eta\) & \((1+\eta)q\)\\
\hline 
    \end{tabular}
\label{tab:placeholder}
\end{table}


Here \(a,b\in\F_q^*\) are such that \(0\neq a^2+b^2 \notin (\F_q^*)^2\). The unique row with $d=2$ is the one where the eigenvalue equals \( x+y\sqrt{a^2+b^2}\in \F_{q^2}\) with  \(x,y\in \F_q\) and, in particular, does not lie in $\F_q$. Further, we put $\eta:=\left(\frac{-1}{\F_q}\right)=(-1)^{(q-1)/2}$, so the last case only happens if $\eta=1$ and in this case $i\in\F_q$ denotes a fixed square root of $-1$ and $\mu\in\F_q^*$. These all add up to
\begin{align*}
\frac{q-\eta}{2}\binom{q}{2}+\frac{q-\eta}{2}\binom{q}{2}+q+(q-\eta)\binom{q}{2}+(q-\eta)(1+\eta)q=q^3-\eta^2q+q=q^3
\end{align*}
as desired.





The case \(n=3\) is fairly straightforward but is more cumbersome to present in a table. A quick summary is below. We will collect according to the characteristic polynomial \(f(x)\), to make it easier to reference the \(n=2\) case, which most of the cases reduce to.  

\begin{enumerate}
    \item Semisimple cases.

\begin{enumerate}
    \item \(f(x)=(x-\lambda_1)(x-\lambda_2)(x-\lambda_3)\), \(\lambda_j \in \F_q\). Up to permutations these have two labelings \([1^+,1^+,1^+]\) and \([1^-,1^-,1^+]\). In these cases the stabilizer has order \(8\), so the size of the orbit is \(\omega_3^+(q)/8\). The number of these classes is \(4\binom{q}{3}\) distinguishing which eigenvalue corresponds to $1^+$ in the second case. 

    \item \(f(x)=(x-\lambda_1)(x-\mu)(x-\mu')\), where \(\mu, \mu' \in \F_{q^2}\setminus \F_q\) are Galois conjugates. There are two possible---primary---labelings \([1^+,2^+]\) and \([1^-,2^-]\). Therefore the number of orbits is $2q\binom{q}{2}$. The stabilizer has order $\omega_1^{\pm}(q)\omega_1^{\pm}(q^2)=4$, so the size of the orbit is \(\omega_3^+(q)/4\). Note that by Proposition \ref{prop:compare_sign_gen} the unique secondary label is in fact the \emph{negative} of the primary label for the block of size $2$ as $d=2,e=m=1$ in this case. However, this does not effect the size of the orbit.

    \item $f(x)=(x-\mu_1)(x-\mu_2)(x-\mu_3)$, where \(\mu_1, \mu_2,\mu_3 \in \F_{q^3}\setminus \F_q\) are Galois conjugates. The primary labeled partition can only be $[3^+]$. For the secondary labeled partition we have $d=3,e=m=1$ in Proposition \ref{prop:compare_sign_gen}, so the secondary label must also be $+$ and the number of such orbits is the number of monic irreducible polynomials over $\F_q$, ie.\ $\frac{q^3-q}{3}$. The stabilizer has order $\omega_1^{+}(q^3)=2$, so the size of these orbits is $\omega_3^+(q)/2$.
    
    \item \(f(x)=(x-\lambda_1)^2(x-\lambda_2)\). There are two possible---primary---labelings \([2^+,1^+]\) and \([2^-,1^-]\). In case of $2$ the secondary labeling is determined by Proposition \ref{prop:compare_sign_gen} again with $d=e=1,m=2$, so the secondary label coincides with the primary label in this case. Hence the number of such orbits is $2q(q-1)$. The stabilizer has order $\omega_1^{\pm}(q)\omega_2^{\pm}(q)=2\cdot2(q\mp \eta)$, so the size of the orbit is $\frac{\omega_3^+(q)}{4(q-\eta)}$ in the first case and $\frac{\omega_3^+(q)}{4(q+\eta)}$ in the second case. 
    
\item \(f(x)=(x-\lambda_1)^3\). The primary labeling is $[3^+]$. The secondary partition is $[1^3]$, so the unique secondary label must be $+$. Hence the number of orbits is \(q\). Each orbit has a single element as these are scalar matrices.

\end{enumerate}
\item Non-semisimple cases
\begin{enumerate}
    \item \(f(x)=(x-\lambda_1)^2(x-\lambda_2)\). The possible---primary---labeled partitions are $[2^+,1^+]$ and $[2^-,1^-]$, but note that only one of them exists in nature depending on $\eta=\pm 1$. Indeed, we have $d=m=1,e=2$ in Proposition \ref{prop:compare_sign_gen}, so the primary label does not depend on the secondary label, but we still have $2$ choices for the secondary label. Hence the number of orbits is $2q(q-1)$. The stabilizer has order $\omega_1^\pm(q)^2=4$ and the size of the orbit is $\omega_3^+(q)/4$.

    \item \(f(x)=(x-\lambda_1)^3\). The primary labeled partition is \([3^+]\). There are $2$ options for the secondary partition:
    \begin{enumerate}
        \item The secondary partition is \([2,1]\). By Proposition \ref{prop:compare_sign_gen} the secondary label of $1$ must be $\eta$ and there are two possibilities for the label of $2$. Hence the number of orbits is $2q$. The stabilizer has order $\omega_1^\pm(q)^2q=4q$ by Theorem \ref{thm:centralizer} ($e_1=2,m_1=e_2=m_2=1$). So the size of the orbit is $\omega_3^+(q)/4q$. 

        \item The secondary partition is $[3]$. We have $d=m=1,e=3$ in Proposition \ref{prop:compare_sign_gen}, so the secondary label must be $\eta$. Hence the number of orbits is $q$. The stabilizer has order $\omega_1^\eta(q)=2$, so the size of the orbit is $\omega_3^+(q)/2$. 
    \end{enumerate}
\end{enumerate}
\end{enumerate}
We have $\omega_3^+(q)=2q(q^2-1)$, so this all adds up to 
\begin{align*}
q(q^2-1)\binom{q}{3}+q(q^2-1)q\binom{q}{2}+\frac{(q^3-q)^2}{3}+\frac{q^2(q^2-1)}{2}+\frac{q^2(q-1)^2}{2}+q+\\
+q^2(q-1)(q^2-1)+q(q^2-1)+q^2(q^2-1)=q^6
\end{align*}
as desired.

\subsection{The general framework: quadratic modules}

While it seems possible that working first over an algebraically closed field (see Corollary \ref{thm:spectral-alg-closed} below) and then applying Galois cohomological arguments can lead to the above results, our aim was to keep the paper self contained hence we formulated and proved everything in elementary terms. To achieve this goal it is more convenient to follow the strategy of \cite{Milnor} and work in the setting\footnote{The main difference is that \cite{Milnor} works under the assumption \(B(tx,y)=B(x,t^{-1}y)\). The homogeneous spaces whose orbits answer these questions are quite different. Let \(S_n\) be the space of symmetric matrices and consider \(GL(n)\) acting on \(M_n\times S_n\) via \(Ad\times Sym_2 : g\cdot (T,Q)=(g^{-1}Tg,g^tQg).\) The problem of isometries and symmetric transformations then deal with orbits on the subvarieties of \(\det TQ \neq 0\) when \(Q^{-1}T^tQ\) is \(T^{-1}\), respectively \(T\).}
of quadratic \(\F[t]\) modules, by which we mean finite dimensional quadratic spaces with an \(\F[t]\) action that satisfies
\begin{equation}\label{eq:quad-module}
    B(tx,y)=B(x,ty)
\end{equation}
for any \(x,y \in V\). (Since we assume $\operatorname{char}(\F)\neq 2$, symmetric bilinear forms are in bijection with quadratic forms.)


In this setup a significant portion of our work is valid over any field of \(\fchar \neq 2\), hence we will only specify to the finite field case when needed. It is clear from the above that the main task is to handle the case when \((V,Q)\) is a quadratic \(\F[t]\)-module isomorphic to
\begin{equation}\label{eq:secondary}
 \bigoplus_{j=1}^l \big(\F[t]/(f^{e_j})\big)^{m_j}   
\end{equation}
for some irreducible \(f\in \F[t]\). The easiest case -- when $l=1$ and $f$ has degree $1$ (so we may assume without loss of generality that $f=t$) -- is treated by the following result. This is analogous to Theorem 3.3 in \cite{Milnor}, the essential difference coming from \(t\) being symmetric and not an isometry is handled by Lemma \ref{lem:class_m=1}.


\begin{theorem}\label{thm:same-size-block} Let \(V=\big(\F[t]/(t^{e})\big)^{m}\) and \(V'=V/tV\). 
\begin{enumerate}
\item Assume that \((V,Q)\) is a quadratic \(\F_q[t]\)-module. For \(x,y \in V'\)  let \(B_{Q'}(x,y)=B_Q(x,t^{e-1}y)\). 
Then \(Q'\) is well defined and is non-degenerate if and only if \(Q\) is non-degenerate.
\item Assume that \((V, Q_1)\) and \((V,Q_2)\) are non-degenerate quadratic \(\F_q[t]\)-modules. Then they are isomorphic as quadratic \(\F_q[t]\)-modules if and only if \((V',Q_1')\) and \((V',Q_2')\) are isomorphic as quadratic spaces.
\end{enumerate}
\end{theorem}

\begin{definition}
 For a field $L$ and positive integer $n$ let us denote by $\cQ_L(n)$ the set of equivalence classes of nondegenerate $n$-dimensional quadratic spaces over $L$. 
\end{definition}
Thus in case $L$ is a finite field, $\cQ_L(n)$ has $2$ elements for any $n$. The following result is analogous to \cite[Theorems 3.3 and 3.4]{Milnor} whose proof is only sketched in \cite{Milnor}.
\begin{theorem}\label{thm:full-descript-quad-modules}
Let \(\F\) be a field, \(f\in \F[t]\) a separable irreducible polynomial of degree \(d\) and let \(L\)  the field \(\F[t]/(f)\). Let $e_1>e_2>\dots>e_l>0$ be integers. 
The isometry classes of non-degenerate quadratic \(\F[t]\)-module structures on \(\oplus_{j=1}^l (\F[t]/(f^{e_j}))^{m_j}\) are in a bijection with 
\[
\cQ_L(m_1)\times \cQ_L(m_2)\times \dots\times \cQ_L(m_l)\ .
\] 
\end{theorem}
\begin{remark}\label{rem:cosocle}\begin{enumerate}[$(a)$]
\item In case $l=1$ (essentially covered by Theorem \ref{thm:same-size-block}) the cosocle $V/fV$ viewed as a quadratic space determines the quadratic space structure on $V$. Note that whenever $l>1$ then the direct summands \((\F[t]/(f^{e_j}))^{m_j}\) ($1\leq j\leq l$) are not uniquely determined. However, 
\begin{equation}\label{eq:functor-pi-j}
\pi_j(V):=\ker(f^{e_j}\colon V\to V)/\left(\ker(f^{e_j}\colon V\to V)\cap fV +\ker(f^{e_j-1}\colon V\to V)\right)
\end{equation}
is an $m_j$-dimensional vector space over $L=\F[t]/(f)$ canonically associated to $V$. Further, $\pi_j(V)$ is equipped with a bilinear form similar to the one defined in Theorem \ref{thm:same-size-block}. The bijection in Theorem \ref{thm:full-descript-quad-modules} sends the isomorphism class of $V$ to the \(l\)-tuple of the isomorphism classes of the quadratic spaces $\pi_1(V),\dots,\pi_l(V)$.
\item Theorem \ref{thm:full-descript-quad-modules} can be interpreted in terms of category theory the following way. Consider the category $\cQ_{\F[t]}$ of quadratic $\F[t]$-modules finite dimensional over $\F$ where the morphisms are isometric embeddings. For each monic irreducible polynomial $f\in \F[t]$ and positive integer $e$ one has a functor $\pi_{e,f}$ as in \eqref{eq:functor-pi-j} (with $e_j=e$) to the category of quadratic spaces over the field $\F[t]/(f)$. The functor $\pi$ then associates to an object $V$ in $\cQ_{\F[t]}$ the orthogonal direct sum of the quadratic spaces $\pi_{e,f}(V)$ for all pairs $(f,e)$. The functor $\pi$ is full, essentially surjective, and detects isomorphisms. However, it is not an equivalence of categories as $V$ has more automorphisms than $\pi(V)$ in general (see Theorem \ref{thm:centralizer}).
\end{enumerate}
\end{remark}

An almost immediate corollary is the following well-known fact that was first proven essentially in \cite{TZ} by different methods.
\begin{corollary}\label{thm:spectral-alg-closed} Assume that \(F\)  is an algebraically closed field of characteristic different from 2. 
\begin{enumerate}
    \item Every \(n\times n\) matrix with entries from \(F\) is conjugate to a symmetric matrix, i.e. if \(X\in M_n(F)\) then there is \(g \in GL_n(F)\) such that \(g^{-1}Xg\) is symmetric.
    \item If two \(n\times n\) symmetric matrices \(X\), \(Y\) are conjugate by an element of \(GL_n(F)\) then they are  conjugate by an element of \(O_n(F)\).
\end{enumerate}
\end{corollary}

\subsection{Outline of the paper} 
In section \ref{sec:primary} we give two proofs of Proposition \ref{thm:lang-steinberg}. The first is based on the Lang-Steinberg theorem, and the (in this case obvious) fact that the problem is solvable over the algebraic closure. This illustrates the role Galois cohomology plays in the problem. In keeping with the spirit of the paper we added another proof which is constructive and based on some elementary observations. This section concludes with the proof of Proposition \ref{thm:orth-decomp}. 

In section \ref{sec:quad-mod} we introduce the general framework of quadratic \(\F[t]\)-modules and reformulate our problem in terms of them. This section also has the proofs of the basic Theorems \ref{thm:same-size-block} and \ref{thm:full-descript-quad-modules} and Corollary \ref{thm:spectral-alg-closed}. 

The final section is again restricted to finite fields and contains the proof of Theorem \ref{thm:secondary}.

\subsection{Acknowledgements}

We thank Eva Bayer-Fluckiger for helpful comments and for pointing us to the paper \cite{Milnor} by Milnor. 

Tóth was supported by NKFIH (National Research, Development and Innovation Office) grant K-152975.

Zábrádi was supported by the MTA–RI Lendület ``Momentum'' Analytic Number Theory and Representation Theory Research Group, by a J\'anos Bolyai Research Scholarship of the Hungarian Academy of Sciences, and by the NKFIH Research Grants K-152975 and K-152227.


\section{ Characteristic polynomials of symmetric matrices over a finite field
}\label{sec:primary}

In this section we will prove propositions ~\ref{thm:lang-steinberg} and \ref{thm:orth-decomp}. We start with the existence of symmetric matrices with any prescribed characteristic polynomial.

\begin{proof}[The proof of Proposition~\ref{thm:lang-steinberg}] Let \(Q\in M_n(\F_q)\) and \(f\in \F_q[t]\), \(\deg f=n\) be given. We want to find a linear transformation \(X\) whose characteristic polynomial is \(f\) such that also 
\(B_Q(Xv,w)=B_Q(v,Xw)\). Clearly it is enough to consider the case when \(f\) is irreducible. 
By Gram--Schmidt orthogonalization we may also assume that the matrix \(Q\) is diagonal, \(Q=\mathrm{diag}(q_1,\dots,q_n)\) with \(q_1,\dots,q_n\in\F_q^*\).

Let \(f(x)=\prod_{j=1}^n (x-\lambda_j)\) where \( \lambda_j\in \F_{q^n} \). The roots \( \lambda_j \) form a single Galois orbit under the Frobenius map \(\sigma: x\mapsto x^q\) and we assume that 
\[ \lambda_2=\lambda_1^\sigma,...,\,\lambda_n=\lambda_1^{\sigma^{n-1}}.
\] 
For any matrix \(Y=(y_{i,j})_{i,j=1}^n\) with entries from \(\overline{\F}_q\) we let \(Y^\sigma\) be the matrix whose entries are \(y_{i,j}^\sigma\). 

To construct \(X\) we start with \(Y=\mathrm{diag}(\lambda_1,...,\lambda_n)\) so that
\[
Y^\sigma = w^tYw 
\]
where \(w\) is the permutation matrix corresponding to the cyclic permutation \((1,2,...,n)\), ie.\ \(we_j=e_{j+1}\) for \(1\leq j\leq n\) with indices taken modulo \(n\). Note that \(w^{-1}=w^t\) and \(\det w=\pm1\).

We want to find a $Q$-symmetric matrix \( X \) with entries in \(\F_q\) such that \(X\) is conjugate to \(Y\), i.e. we need a matrix \(g \in GL_n(\overline{\F}_q)\) such that 
\begin{equation}\label{eq:Q-symmetry}
 Qg^{-1}Yg=(g^{-1}Yg)^tQ=g^tY(g^{-1})^tQ   
\end{equation}

and 
\begin{equation}\label{eq:def-over-Fq}
g^{-1}Yg=(g^{-1}Yg)^\sigma =  (g^{-1})^\sigma Y^\sigma g^\sigma = (g^{-1})^\sigma w^tYw   g^\sigma.
\end{equation}

Now \eqref{eq:Q-symmetry} will hold if \(g \in SO(Q, \overline{\F}_q)\). Indeed, since both $Q$ and $Y$ are diagonal, we have $QY=YQ$, and \(g^tQg=Q\) gives \((g^{-1})^tQ=Qg\) and \(g^tQ=Qg^{-1}\), whence \(g^tY(g^{-1})^tQ=g^tYQg=g^tQYg=Qg^{-1}Yg\).

Turning to \eqref{eq:def-over-Fq}, put \(u:=g^\sigma g^{-1}\). Then \(g^\sigma=ug\) and the right hand side of \eqref{eq:def-over-Fq} equals
\[
g^{-1}u^{-1}w^tYwug=g^{-1}(wu)^{-1}Y(wu)g\ .
\]
Hence \eqref{eq:def-over-Fq} holds as soon as \(wu\) commutes with \(Y\), in particular, whenever \(wu\) is a diagonal matrix. Therefore it suffices to find a diagonal matrix \(\tau\in GL_n(\overline{\F}_q)\) such that \(u:=w^t\tau\) lies in \(SO(Q,\overline{\F}_q)\), and then to solve
\begin{equation}\label{eq:lang-steinberg}
g^\sigma g^{-1}=u=w^t\tau
\end{equation} 
with \(g\in SO(Q, \overline{\F}_q)\).

For the first task note that \(wQw^t=\mathrm{diag}(q_n,q_1,\dots,q_{n-1})\) as we have \(wQw^te_{j+1}=wQe_j=q_je_{j+1}\). So for any diagonal \(\tau\) we compute
\[
u^tQu=\tau wQw^t\tau=\tau^2\,\mathrm{diag}(q_n,q_1,\dots,q_{n-1})\ .
\]
Choose \(\tau=\mathrm{diag}(\tau_1,\dots,\tau_n)\) with \(\tau_1^2=q_1/q_n\) and \(\tau_{j}^2=q_j/q_{j-1}\) for \(2\leq j\leq n\), which is possible in \(\overline{\F}_q\). Then \(u^tQu=Q\), ie.\ \(u\in O(Q,\overline{\F}_q)\). Moreover, \((\det\tau)^2=\prod_{j}q_j/\prod_jq_j=1\), so \(\det \tau=\pm1\) and replacing \(\tau_1\) by \(-\tau_1\) if necessary we may assume \(\det\tau=\det w\). Then \(\det u=\det w\det\tau=(\det w)^2=1\), so \(u\in SO(Q,\overline{\F}_q)\).

Finally, \(Q\) has entries in \(\F_q\), so \(SO(Q)\) is a linear algebraic group defined over \(\F_q\) whose Frobenius endomorphism is \(g\mapsto g^\sigma\). Since \(SO(Q)\) is connected\footnote{The set of those \(g\in O(Q,\overline{\F}_q)\) for which \(g+1\) is invertible is in bijection with \(Q\)-antisymmetric matrices via \(g \mapsto (g-1)(g+1)^{-1}\). From this connectedness follows, see for example \cite{Springer}}, Lang's theorem \cite{Lang} (see also \cite{Steinberg}) shows that the map \(h\mapsto h^{-1}h^\sigma\) from \(SO(Q,\overline{\F}_q)\) to itself is onto. Taking \(h\in SO(Q,\overline{\F}_q)\) with \(h^{-1}h^\sigma=u^{-1}\) and putting \(g=h^{-1}\) we obtain \(g^\sigma g^{-1}=(h^\sigma)^{-1}h=(h^{-1}h^\sigma)^{-1}=u\), ie.\ a solution of \eqref{eq:lang-steinberg} in \(SO(Q,\overline{\F}_q)\). The matrix \(X=g^{-1}Yg\) then has entries in \(\F_q\), is \(Q\)-symmetric and has characteristic polynomial \(f\).
\end{proof}

It is possible to proceed in a more constructive manner. To do that consider  \(a \in \F_{q^n}\) a root of \(f(t)\). Clearly \(A:x\mapsto ax\) is a linear map of \(\F_{q^n}\simeq \F_q^n\) (as vector spaces) and has characteristic polynomial \(f\).  The map \(A\) is also symmetric with respect to \( Q_\alpha(x,y) =\Tr_{\mathbb{F}_{q^n}/\mathbb{F}_q}(\alpha xy)\) for any $\alpha\in \F^*_{q^n}$. 
\begin{lemma}\label{lem:compare_sign_1dim}
We have
\[
\left(\frac{Q_\alpha}{\F_q}\right)=(-1)^{n+1}\left(\frac{\alpha}{\F_{q^n}}\right)\ .
\]
\end{lemma}
\begin{proof}
At first we treat the case $\alpha=1$. The determinant of \(Q_1\) is the same as the discriminant \(\Delta(f)^2\), where \
\[
\Delta(f)=\prod_{1\leq i<j\leq n} (a_i-a_j)\in \F_{q^n}.
\]
Here \(a_i=a^{q^{i-1}}\) are the other roots of 
\( f \). Therefore, since \(\F_{q^n}/\F_q\) is a cyclic extension, \(\det Q_1\) itself is a square in \( \F_q \) if \(n\) is odd since in this case $\Delta(f)$ is fixed by the $q$-Frobenius hence lies in $\F_q$. On the other hand, $\Delta(f)$ does not lie in $\F_q$ when \(n\) is even as in this case the $n$-cycle has sign $-1$ showing $\Delta(f)^q=-\Delta(f)$. In particular, $\Delta(f)^2$ is not in $(\F_q^*)^2$ if $n$ is even. So we have $\left(\frac{Q_1}{\F_q}\right)=(-1)^{n+1}$ as claimed.

For the general case pick an $\F_q$-basis $e_1,\dots,e_n$ in $\F_{q^n}$. Then the matrix of $Q_1$ in this basis is $B=((b_{ij}))_{1\leq i,j\leq n}$ where $b_{ij}=\Tr_{\F_{q^n}/\F_q}(e_ie_j)$ and the matrix of the multiplication-by-$\alpha$ map is $A_\alpha=((a_{rj}))_{1\leq r,j\leq n}$ where $\alpha e_j=\sum_{r=1}^n a_{rj}e_r$. So we compute 
\begin{align*}
\Tr_{\F_{q^n}/\F_q}(\alpha e_ie_j)=\Tr_{\F_{q^n}/\F_q}\left(\sum_{r=1}^na_{rj} e_ie_r\right)=\sum_{r=1}^na_{rj}\Tr_{\F_{q^n}/\F_q}\left( e_ie_r\right)=\sum_{r=1}^nb_{ir}a_{rj}
\end{align*}
showing that the matrix of the bilinear form $Q_\alpha$ is $BA_{\alpha}$ in the basis $e_1,\dots,e_n$. The statement follows noting that $\det A_\alpha$ is the relative norm $N_{\F_{q^n}/\F_q}(\alpha)$ which is a square in $\F_q^*$ if and only if so is $\alpha$ in $\F_{q^n}^*$.
\end{proof}

\begin{proof}[Second proof of Proposition \ref{thm:lang-steinberg}]
Let $Q$ and $f\in \F_q[t]$ be as in the statement. Taking direct sums we may assume without loss of generality that $f$ is irreducible so that $\F_{q^n}\cong \F_q[t]/(f)$ and let $a\in\F_{q^n}$ be a root of $f$. On the other hand there is an $\alpha\in \F_{q^n}^*$ such that $Q$ is equivalent to $Q_\alpha$ by Lemma \ref{lem:compare_sign_1dim} as we may choose $\alpha$ to be either a square or not. So the statement follows as the multiplication by $a\in \F_{q^n}$ is symmetric with respect to $Q_\alpha$ as noted above.
\end{proof}

\begin{proof}[The proof of Proposition~\ref{thm:orth-decomp}]
Each \(v\in V\) can be uniquely written as \(\sum_j v_j\) where \(v_j \in V_j\). Let \(\pi_j: v\mapsto v_j\) be the orthogonal projection from \(V\) to \(V_j\). Because the summands are orthogonal (see Lemma \ref{lem:primary}) we have \(B_Q (v,v') =\sum_j B_Q( \pi_j v,\pi_j w)\) for all \(v,w\in V\). If \(V=\bigoplus_{j=1}^kV_j'\) is another orthogonal decomposition with the same labeling then there are isometries \(\phi_j: V_j \to V_j'\) that glue together to give an isometry 
\[
\phi=\sum_j \phi_j\pi_j:V\to V.
\] 

Therefore the group $O_n^{\varepsilon}(\F_q)$ acts transitively on the set of orthogonal direct sum decompositions $V=\bigoplus_{j=1}^kV_j$ matching the partition $\lambda$ with fixed labeling $\epsilon$. The stabilizer of one such decomposition is the subgroup $O_{n_1}^{\epsilon(1)}(\F_q)\times\cdots\times O_{n_k}^{\epsilon(k)}(\F_q)$ in $O_n^\varepsilon(\F_q)$, so the orbit has size $N(\lambda,\epsilon)$ as claimed.
\end{proof}

\section{Quadratic \(\F[t]\)-modules}\label{sec:quad-mod}

\subsection{Symmetric matrices and quadratic \(\F[t]\)-modules.}
We start by providing alternative descriptions of the problem. We will work over an arbitrary field \(\F\) such that \(\fchar \F\neq 2\). 


\begin{definition}
Let \(\F\) be a field  of characteristic different from 2. A quadratic \(\F[t]\)-module is a finite dimensional  quadratic space \((V,Q)\) over  \(\F\) with an \(\F[t]\) action, such that the associated bilinear form \(B_Q\) satisfies
\begin{equation}\label{eq:quaf-ft-module}
B_Q(tx,y)=B_Q(x,ty)
\end{equation}
for any \(x,y\in V\). 

We will say that the quadratic space is non-degenerate if the quadratic form \(B\) is non-degenerate.

Two quadratic modules over \(\F[t]\) are isometric (over \(\F[t]\)) if  there is an \(\F[t]\)-module isomorphism
\(g:V_1\to V_2\)  such that \(Q_2(gx)=Q_1(x)\) for all \(x\in V_1\).
\end{definition}
\begin{remark}
Note that it is possible for two quadratic \(\F[t]\) modules to be isomorphic both as \(\F[t]\) modules and as quadratic spaces over \(\F\) but yet not as quadratic \(\F[t]\) modules, as the example
\(t:\F^2\to \F^2, t\cdot(x,y)=(y,x)\) shows.
\end{remark}

Let \(\F\) be a field of \(\fchar \neq 2\) and \(Q\) an \(n\times n\) symmetric matrix with entries from \(\F\). Consider the bilinear on \(\F^n\) given by \(B_Q(v,w)=v^tQw\). A matrix \(T\) is \(Q\)-symmetric if \(B_Q(Tv,w)=B_Q(v,Tw)\) for al \(v,w\), or equivalently if \(T^tQ=QT\). A linear automorphism \(g\) is \(Q\)-orthogonal, \(g\in O(Q)\) if \(B_Q(gv,gw)=B_Q(v,w)\) for all \(v,w\), or in matrix form, if \( g^tQg=Q\). 
\begin{lemma}\label{lem:symm_matrix=quad_mod}
The \(O(Q)\) orbits of \(Q\)-symmetric matrices are in bijection with isometry classes of \(n\)-dimensional quadratic \(\F[t]\)-modules \((V,B)\) which are \(\F\)-linearly isometric to \((\F^n,B_Q)\).
\end{lemma}
\begin{proof}
A \(Q\)-symmetric matrix \(T\) leads to the \(\F[t]\) quadratic module \((\F^n,B_Q)\) as above. If \(T_1,T_2\) are conjugate by  \(g \in O(Q)\) then \(g\) gives rise to an intertwining operator between the two actions of \(\F[t]\) arising from \(t\mapsto T_1\) respectively \(T_2\).

Conversely assume that \((V,B)\) is a quadratic \(\F[t]\)-module that is linearly isometric to \((\F^n,B_Q)\). Then as an \(F\)  vector space \(V\) has a basis \(v_1,..,v_n\), whose Gram-matrix is \(Q\).
Let  \(T\) be the matrix of \(v\mapsto tv\). If \(v_1',...,v_n'\) is another basis with Gram matrix \(Q\) then the associated \(T'\) is clearly conjugate to \(T\) by an orthogonal matrix.\end{proof}


The following standard lemma is needed for the proof of Proposition \ref{thm:orth-decomp}.
\begin{lemma}\label{lem:primary}
Assume that \((V,Q)\) is a quadratic \(\F[t]\)-module killed by $f$ for some polynomial \(f=\prod_j f_j^{e_j}\) where \(f_j\) are different irreducible polynomials. If \(V_j=\ker f_j^{e_j}\) then the \(V_j\)-s are orthogonal and
\begin{equation*}
(V,Q)\simeq \oplus_j (V_j,Q_j)
\end{equation*}
where \(Q_j=Q_{|V_j}\).
\end{lemma}
\begin{proof}
Only the orthogonality needs proof. Assume that \(g,h\in \F[t]\) are relatively prime and that \(V=V_1\oplus V_2\) where  \(gV_1=0\) and \(hV_2=0\). Let \(a,b\in \F[t]\) be such that \(ag+bh=1\). 
If \(v_1\in V_1\) and \(v_2\in V_2\) then
\[
Q(v_1,v_2)=Q((ag+bh)v_1,v_2)=Q(agv_1,v_2)+Q(v_1,bhv_2)=0.
\]
\end{proof}

\subsection{The proof of Theorem~\ref{thm:same-size-block}}

We need to characterize the isomorphism classes of quadratic \(\F[t]\)-modules whose underlying space is \[ \bigoplus_{j=1}^{k} \big(\F[t]/(f^{n_j})\big)^{m_j}\ .  \] We
will use a double induction on \(k\) and for the individual factors on \(m\).
We start with the base  \(k=m_1=1\).

\begin{lemma}\label{lem:class_m=1}
The non-degenerate quadratic \(\F[t]\)-module structures on \(V=\F[t]/(t^e)\) are in bijection with \(\F^*/(\F^*)^2\).  
\end{lemma}

\begin{proof}
We start with a few observations. The \(\F\)-vector space \(V\) has a basis \(1,t,...,t^{e-1}\). Therefore any quadratic space structure is determined by the values \(B(1,t^j)=c_j\in \F\), \(j=0,1,...,e-1\) which is non-degenerate exactly when \(c_{e-1} \neq 0\). 

We define a linear form \(L_1\) on \(V\) by
\[
L_1(\textstyle{\sum_{j=0}^{e-1}} a_j t^j)=a_{e-1}.
\] 
For any  \(\phi \in \F[t]/(t^e) \) let also define 
\[L_\phi(f)=L_1(\phi f) \text{ and } B_\phi(f,g)=L_\phi(fg).
\]
Clearly \(B_\phi\) satisfies \(B_\phi(rf,g)=B_\phi(f,rg)\) and so gives rise to an \(\F[t]\)-quadratic space. Conversely for any quadratic \(\F[t]\)-module structure on \(V\) there is a unique \(\phi\) such that  \(B=B_\phi\), namely \(\phi= \sum_{j=0}^{e-1} B(1,t^{e-1-j} ) t^j\). Moreover \( B_\phi\) is non-degenerate if and only if \( \phi(0)\neq 0\). 

Now let \(T\in Hom_{\F[t]}(V,V)\). If \(T(1)=\alpha\in \F[t]/(t^e)\), then  \(T(f)= \alpha f\) and so \(T\) induces the following action on the bilinear forms  \[B_\phi \mapsto B_{\alpha^2\phi}.\]

If \(\phi = 1 +t\beta\), \(\beta \in \F[t]/(t^e)\) and \(\alpha = \sum_{j=0}^{n-1} \binom{1/2}{j} \beta^j t^j\) then \(\alpha^2=\phi\). Therefore given \(\phi \in \F[t]/(t^e)\), \(\phi(0)\neq 0\), the equation \(\alpha^2=\phi\) is solvable if and only if \(\phi(0) \in (\F^*)^2\) proving the claim.    
\end{proof}

\begin{proof}[The proof of Theorem \ref{thm:same-size-block}.] We will use induction. The case \(m=1\) follows from the lemma. Assume now that \(m>1\) and that a quadratic \(\F[t]\)-module structure is given on \(V=\big(\F[t]/(t^e)\big)^m\) by a bilinear form \(B\). We define a bilinear form \(B'\) on \(V'=V/tV\simeq \F^m\) as follows. Let \(x',y'\in V'\) and choose \(x,y\) some pre-image for them in \(V\). Then the expression
\[
B'(x',y')=B(x,t^{n-1}y)
\]
is well defined, since \(B(x+tz,t^{n-1}(y+tw))=B(x,t^{n-1}y)\). We will call this the reduction of the quadratic space.

Note that  if \(B\) is non-degenerate on \(V\) then its reduction \(B'\) is non-degenerate on \(V'\). To see this assume that \(x'\neq 0\) and that \(B(x',y')=0\) for all \(y'\in V'\). Given any preimage \(x\) of \(x'\) we know that \(x\notin tV\) and so \(t^{n-1}x \neq 0\) in \(V\). However for any \(y\in V\) we have  \(B(t^{n-1}x,y)=B(x,t^{n-1}y) = B'(x',y')=0\). 

Assume that we have \(B_1,B_2\) bilinear forms on \(V\) giving rise to quadratic $\F[t]$-modules with underlying module \(V\). If they are in the same class, then the same is true for their reductions \(B_1',B_2'\). 

Conversely if there is \(T': V'\to V'\) such that \(B_1'(T'x',T'y')=B_2(x',y')\). Choose some element  
\(x' \in V'\) such that \(B'_1(x',x')=a\neq 0\). If \(y'=T'x'\) then \(B_2'(y',y')=a\) as well. Take a preimage \(x\) of \(x'\) and \(y\) of \(y'\). The submodules generated by \(x\) and \(y\) are isomorphic to \(\F[t]/(t^e)\) and with the restrictions of \(B_1\) and \(B_2\) they are isomorphic as quadratic modules by the case \(n=1\). Moreover their orthogonal complements are quadratic spaces on \((\F[t]/(t^e))^{m-1}\) whose reductions are isomorphic hence isomorphic by the inductive hypothesis. This proves the claim.
\end{proof}

\begin{remark}\label{remark:functor_full}
Fix the integers $e$ and $m$ and put $V=\big(\F[t]/(t^e)\big)^m$. We may consider the category $\mathcal{Q}_{\F}(e,m)$ whose objects are quadratic $\F[t]$-modules $(V,Q)$ and the arrows are isometries. The above proof shows that in fact the association $(V,Q)\mapsto (V/tV,Q')$ is a functor from $\mathcal{Q}_{\F}(e,m)$ to $\mathcal{Q}_{\F}(1,m)$ that is full and essentially surjective. However, this functor is not faithful (unless $e=1$) as there are more automorphisms in $\mathcal{Q}_{\F}(e,m)$ (see Proposition \ref{prop:homogeneous}).
\end{remark}

\begin{corollary}\label{cor:Q_vs_Q'}
Let \(V=\big(\F[t]/(t^e)\big)^m\) and let \(Q\) be such that 
\(( V,Q)\) is a quadratic \(\F[t]\) module. If \(Q'\) is the associated quadratic form on \(\F^m\simeq V/tV\) then the determinant of \(Q\) as a quadratic form on \(V\) as an \(\F\)-vectorspace is 
\[
(-1)^{me(e-1)/2}(\det Q')^{e}\ .
\]
\end{corollary}

\begin{proof}
As in the proof of Theorem \ref{thm:same-size-block} we may assume that \(Q'=\sum_j a_jx_j^2\) is diagonal and that \(V\) is an orthogonal direct sum of quadratic spaces \((V_j,B_j)\) where \(V_j=\F_q[t]/(t^e)\) and \(B_j(t^k,t^l)=a_j\delta_{k,e-1-l}\).

Therefore it is enough to show that in case \(m=1\) that \[\det B_j=a_j^{e}(-1)^{e(e-1)/2}\] which is easily established by induction on \(e\) since the matrix of \(B_j\) is anti-diagonal.
\end{proof}

\begin{remark}
Note that over a finite field \(\F_q\) this gives a simple criterion for the existence of a quadratic  \(\F_q[t]\) module structure on \(V=\big(\F_q[t]/(t^e)\big)^m\). If \(e\) is odd, such a module exists for any \(Q\). However if \(e\) is even, such a quadratic module exists if and only if  \(\legsym{Q}{\F_q}=\legsym{-1}{\F_q}^{me(e-1)/2}\). 
\end{remark}

\subsection{Theorem~\ref{thm:full-descript-quad-modules} in a special case}

We consider first  the case of nilpotent matrices (ie.\ $f=t$). The general case will be reduced to this. We start with a general lemma as follows.


\begin{lemma}\label{orthogonalinv}
Let $(V,B)$ be a quadratic $\F[t]$-module and $U\leq V$ be an $\F[t]$-submodule. Then $$U^\perp=\{v\in V\mid B(u,v)=0\text{ for all }u\in U\}$$
is also an $\F_q[t]$-submodule.
\end{lemma}
\begin{proof}
$U^\perp$ is clearly an $\F$-subspace, so we only need to check that whenever $v\in U^\perp$ then we have $tv\in U^\perp$. For this we compute $B(u,tv)=B(tu,v)=0$ for any $u\in U$ since $tu\in U$ and $v\in U^\perp$.
\end{proof}

For a partition $\lambda=[e_1^{m_1},\dots,e_l^{m_l}]$ of $n=|\lambda|=m_1e_1+\dots +m_le_l$ with $e_1>\dots>e_l$ we put \[V_\lambda:=\left(\F[t]/(t^{e_1})\right)^{m_1}\oplus\dots\oplus \left(\F[t]/(t^{e_l})\right)^{m_l}\ .\] Our goal is to classify quadratic $\F[t]$-modules $(V_\lambda,B)$ (ie.\ whose underlying $\F[t]$-module is isomorphic to $V_\lambda$). 

\begin{lemma}\label{lem:biggest_block_nondeg}
Let $(V_\lambda,B)$ be a quadratic $\F[t]$-module. Then the restriction of $B$ to the $\F[t]$-module $U_1:=\left(\F[t]/(t^{e_1})\right)^{m_1}\leq V_\lambda$ is nondegenerate.
\end{lemma}
\begin{proof}
By Theorem \ref{thm:same-size-block}(1) it suffices to show that the bilinear form $B_1$ on $U_1/tU_1$ given by $B_1(x,y):=B(\widetilde{x},t^{e_1-1}\widetilde{y})$ is nondegenerate. Here $\widetilde{x},\widetilde{y}\in U_1$ denotes any lift of $x,y\in U_1/tU_1$. Assume $0\neq y\in U_1/tU_1$ is arbitrary. Then $t^{e_1-1}\widetilde{y}$ is a nonzero element in $U_1\leq V_\lambda$, so there is an element $x'\in V_\lambda$ such that $B(x',t^{e_1-1}\widetilde{y})\neq 0$. In particular, $t^{e_1-1}x'\neq 0$ as we compute $B(t^{e_1-1}x',\widetilde{y})=B(x',t^{e_1-1}\widetilde{y})\neq 0$. So the class $x$ of $x'$ in $U_1/tU_1\cong V_\lambda/\ker(t^{e_1-1}\colon V_\lambda\to V_\lambda)$ satisfies $B_1(x,y)=B(x',t^{e_1-1}\widetilde{y})\neq 0$.
\end{proof}

\begin{prop}\label{prop:secondary_orthogonal_direct_sum}
Let $(V_\lambda,B)$ be a quadratic $\F[t]$-module. Then there is an \emph{orthogonal} direct sum decomposition \[V_\lambda=U_1\oplus\dots\oplus U_l\] where $U_j\cong \left(\F[t]/(t^{e_j})\right)^{m_j}$. The restriction of $B$ to each direct summand $U_j$ ($j=1,\dots,l$) is nondegenerate.
\end{prop}
\begin{proof}
By Lemma \ref{lem:biggest_block_nondeg} we may take $U_1$ to be $\left(\F[t]/(t^{e_1})\right)^{m_1}\leq V_\lambda$ for \emph{any} (ie.\ not necessarily orthogonal) direct sum decomposition of $V_\lambda$. The statement follows by induction on $l$ by passing to the orthogonal complement $U_1^\perp$ using Lemma \ref{orthogonalinv}.
\end{proof}


Note that the above decomposition is not unique: we may  choose $U_1$ to be any submodule of $V_\lambda$ isomorphic to $\left(\F[t]/(t^{e_1})\right)^{m_1}$. However, the quotient spaces $U_j/tU_j$ ($j=1,\dots,l$) are uniquely determined as they can be identified with 
$$\pi_j(V_\lambda):=\ker(t^{e_j}\colon V_\lambda\to V_\lambda)/\left(\ker(t^{e_j}\colon V_\lambda\to V_\lambda)\cap tV_\lambda +\ker(t^{e_j-1}\colon V_\lambda\to V_\lambda)\right)\ .$$

Note that $\dim_{\F}\pi_j(V_\lambda)=m_j$. We denote by $B_j$ ($j=1,\dots,l$) the symmetric bilinear form on $\pi_j(V_\lambda)\cong U_j/tU_j$ corresponding to the restriction of $B$ to $U_j$ by Theorem \ref{thm:same-size-block}(1).

\begin{lemma}\label{lem:B_j_well_defined}
The bilinear form $B_j$ on $\pi_j(V_\lambda)$ does not depend on the choice of the direct sum decomposition in Proposition \ref{prop:secondary_orthogonal_direct_sum}.
\end{lemma}
\begin{proof}
We may directly define the symmetric bilinear form $B_j$ for elements of $\pi_j(V_\lambda)$ as follows $\widetilde{B}_j(u,v):=B(\widetilde{u},t^{e_j-1}\widetilde{v})$ where $\widetilde{u}\in \ker(t^{e_j}\colon V_\lambda\to V_\lambda)$ (resp.\ $\widetilde{v}\in \ker(t^j\colon V_\lambda\to V_\lambda)$) is any choice of representative of the element $u\in \pi_j(V_\lambda)$ (resp.\ $v\in \pi_j(V_\lambda)$). We have already seen in the proof of Lemma \ref{lem:biggest_block_nondeg} that this is well-defined and coincides with the original definition $B_j$ in case $j=1$. The general case follows by induction on $l$ and passing to the orthogonal complement $U_1^\perp$.
\end{proof}

\begin{remark}
The association $\pi_j\colon (V_\lambda,B)\mapsto (\pi_j(V_\lambda),B_j)$ is a functor from quadratic $\F[t]$-modules (killed by some power of $t$) to quadratic spaces over $\F$ for any positive integer $j$. 
\end{remark}

For \(\F[t]/(t^e)\) and $a\in \F^*$ let \(H_{e,a}\) be the hyperbolic quadratic form for the standard basis
 \(1,t, ...,t^{e-1}\) of parameter $a$, i.e  \[ H_{e,a}(t^i,t^j)=a\delta_{i,e-j-1}.\] 
Here and in what follows we identify \(\F[t]/(t^e)\) with polynomials of order less than \(e\). As already seen above, multiplication by \(t\) is symmetric. For simplicity we will denote this quadratic \(\F[t]\)-module by \(V_{e,a}\).

\begin{prop}\label{prop:bijection-general-nilpotent}
Let \(\F\) be a field and let $e_1>e_2>\dots>e_l>0$ and $m_1,\dots,m_l>0$ be integers. The isometry classes of non-degenerate quadratic \(\F[t]\)-module structures on \(V_\lambda=\oplus_{j=1}^l (\F[t]/(t^{e_j}))^{m_j}\) are in a bijection with 
\[
\cQ_\F(m_1)\times \cQ_\F(m_2)\times \dots\times\cQ_\F(m_l).
\] 
\end{prop}
\begin{proof}
First of all, any $\F[t]$-linear isometry $\phi\colon (V_\lambda,B)\to (V_\lambda,B')$ induces an equivalence between $B_j$ and $B'_j$ for all $j=1,\dots,l$ since $\pi_j$ is a functor. Conversely, for the existence of a quadratic $\F[t]$-module $(V_\lambda,B)$ such that $B_j$ is equivalent to a given $B'_j$ for all $j=1,\dots,l$ we may assume without loss of generality that the matrix of $B'_j$ is diagonal $\mathrm{diag}(a^{(j)}_1,\dots,a^{(j)}_{m_j})$ for all $j=1,\dots,l$ using Gram--Schmidt orthogonalization. Therefore $(V_\lambda,B)$ can easily be constructed as a direct sum of $\bigoplus_{k=1}^{m_j}V_{e_j,a^{(j)}_{k}}$ and ($j=1,\dots l$).

Finally, assume that we have two quadratic $\F[t]$-modules $(V_\lambda,B)$ and $(V_\lambda,B')$ such that $B_j$ is equivalent to $B'_j$ for all $j=1,\dots,l$. By Proposition \ref{prop:secondary_orthogonal_direct_sum} we may write $(V_\lambda,B)$ (resp.\ $(V_\lambda,B')$) as an orthogonal direct sum $V_\lambda=U_1\oplus\dots\oplus U_l$ (resp.\ $V_\lambda=U'_1\oplus\dots\oplus U'_l$). Hence we may apply Theorem \ref{thm:same-size-block} to find an isometry between $U_j$ and $U'_j$ since $B_j$ is equivalent to $B'_j$ ($j=1,\dots,l$). The statement follows by gluing these isometries together.
\end{proof}

\subsection{The proof of Theorem~\ref{thm:full-descript-quad-modules} and Corollary~\ref{thm:spectral-alg-closed}}

We finish this section by reducing the case of general irreducible separable $f\in \F[t]$ to $f=t$. Let $L/\F$ be a finite separable field extension of degree $d$. In particular, the trace map $\Tr_{L/\F}\colon L\to \F$ is nonzero (hence onto). Whenever $B\colon L^n\times L^n\to L$ is a bilinear form on the vectorspace of dimension $n$, the composite map $\Tr_{L/\F}\circ B\colon L^n\times L^n\to \F$ is $\F$-bilinear and $L$-balanced, ie.\ whenever $\lambda\in L$ then we have $\Tr_{L/\F}(B(\lambda x,y))=\Tr_{L/\F}(B(x,\lambda y))$ as we have $B(\lambda x,y)=\lambda B(x,y)=B(x,\lambda y)$.

The following lemma generalizes Lemma 1.1 from \cite{Milnor} which treats the Hermitian case.
\begin{lemma}\label{lem:trace_induces_bijection}
The map $B\mapsto \Tr_{L/\F}\circ B$ is an $\F$-linear bijection between the set of $L$-bilinear forms on $L^n$ and the set of $L$-balanced $\F$-bilinear forms on $L^n$ with values in $\F$. It induces a bijection between symmetric (resp.\ non-degenerate, resp.\ symmetric non-degenerate) forms on both sides.
\end{lemma}
\begin{proof}
The map $B\mapsto \Tr_{L/\F}\circ B$ is $\F$-linear and injective since $\Tr_{L/\F}$ is nonzero. Indeed, whenever $B(x,y)\neq 0$ we may choose $\lambda\in L$ so that $\Tr_{L/\F}(B(\lambda x,y))=\Tr_{L/\F}(\lambda B(x,y))\neq 0$. Now the space of $L$-bilinear forms on $L^n$ has dimension $n^2$ over $L$ hence dimension $n^2d$ over $\F$. On the other hand, the space of $L$-balanced $\F$-bilinear forms on $L^n$ with values in $\F$ can be identified with the $\F$-vectorspace $Hom_{\F}(L^n\otimes_L L^n,\F)$ which also has dimension $n^2d$ showing $B\mapsto \Tr_{L/\F}\circ B$ is a bijection. Moreover, $B_{op}(x,y):=B(y,x)$ is also a bilinear form that corresponds to $\Tr_{L/\F}\circ B_{op}$ under this bijection. Therefore $B$ is symmetric if and only if $B=B_{op}$ if and only if $\Tr_{L/\F}\circ B=\Tr_{L/\F}\circ B_{op}$ if and only if $\Tr_{L/\F}\circ B$ is symmetric. Finally, $B$ is non-degenerate if and only if so is $\Tr_{L/\F}\circ B$ using again the non-vanishing of the field trace \(\Tr_{L/\F}\). 
\end{proof}
\begin{remark}
The map $B\mapsto \Tr_{L/\F}\circ B$ is an equivalence of categories.
\end{remark}
\begin{proof}[Proof of Theorem \ref{thm:full-descript-quad-modules}]
Let $f\in \F[t]$ be a separable irreducible polynomial and put $L:=\F[t]/(f)$. By Hensel's lemma $L$ can be identified with a subfield of the ring $\F[t]/(f^n)$ for any positive integer $n$, so we have an isomorphism $L[T]/(T^n)\cong \F[t]/(f^n)$ (where $T$ corresponds to the class of $f$ in $\F[t]/(f^n)$). By Lemma \ref{lem:trace_induces_bijection} we are reduced to the case when $f=t$ which is proven in Proposition \ref{prop:bijection-general-nilpotent}.
\end{proof}

\begin{proof}[Proof of Corollary \ref{thm:spectral-alg-closed}] For an algebraically closed field there is only one class of non-degenerate quadratic forms in each dimension. Therefore all quadratic \(\F[t]\)-modules that are isomorphic as \(\F[t]\)-modules are also isomorphic as quadratic \(\F[t]\)-modules. Moreover by the same theorem any \(\F[t]\)-module is isomorphic to a quadratic \(\F[t]\)-module for some quadratic form.

By Lemma \ref{lem:symm_matrix=quad_mod} this means that any conjugacy class is represented by a \(Q\)-symmetric matrix, and here \(Q\) can be taken to the identity. By the same lemma we also have that any two symmetric matrices that are \(GL(n,\F)\) conjugate are also \(O(n,\F)\)-conjugate.    
\end{proof}

\section{Isometry classes of symmetric matrices over a finite field}

Let $\F_q$ be a finite field $\lambda=[e_1^{m_1},\dots,e_l^{m_l}]$ be a partition. Our goal is to compute the order of the isometry group of the quadratic $\F_q[t]$-module $(V_\lambda,B)$ defined in the previous section. By Proposition \ref{prop:bijection-general-nilpotent} we may associate to the pair $(V_\lambda,B)$ an element in $\cQ_{\F_q}(m_1)\times\dots\times\cQ_{\F_q}(m_l)$. Moreover, since $\F_q$ is a finite field each set $\cQ_{\F_q}(m_j)$ ($j=1,\dots,l$) has two elements depending on whether the determinant of $B_j$ is a square in $\F_q$ or not. So we may further attach the tuple $(\delta_1,\dots,\delta_l)\in\{\pm 1\}^l$ where $\delta_j=\left(\frac{\det B_j}{\F_q}\right)$ ($j=,1\dots,l$).

At first we need to count the number of isometries in the homogeneous case $\lambda=[e^m]$ of Theorem \ref{thm:same-size-block}. For this we have the following baby case when $m=1$.

\begin{lemma}\label{lem:intertwine}
Let $(\F_q[t]/(t^e),B)$ be a quadratic $\F_q[t]$-module. Then the only $\F_q[t]$-linear isometries $(\F_q[t]/(t^e),B)\to (\F_q[t]/(t^e),B)$ are given by multiplication by $\pm 1$.
\end{lemma}
\begin{proof}
By Lemma \ref{lem:class_m=1} we may assume without loss of generality that we have $B(t^i,t^j)=a\delta_{i,e-1-j}$ for some $a\in \F^*$. Assume that $\phi\colon \F_q[t]/(t^e)\to \F_q[t]/(t^e)$ is an $\F_q[t]$-linear isometry. Then by linearity $\phi$ is completely determined by $\phi(1)=c_0+c_1t+\dots+c_{e-1}t^{e-1}$. We have \( B(\phi(1),\phi(t^{e-1}))=ac_0^2\), so \(c_0=\pm 1\). Since \( B(\phi(1),\phi(t^{e-2}))=2ac_0c_1\) it follows that and \(c_1=0\) and inductively \(c_j=0\) for \( j=1,..,e-1\).
\end{proof}

\begin{prop}\label{prop:homogeneous}
Assume that $(V_\lambda,B)$ is a quadratic $\F_q[t]$-module such that $V_\lambda\cong \big(\F_q[t]/(t^e)\big)^m$, ie.\ $\lambda=[e^m]$. Put $\delta\in\{\pm1\}$ for the sign of the quadratic form $Q'$ on $V_\lambda/tV_\lambda$ corresponding to $B$ in Theorem \ref{thm:same-size-block}. Then the cardinality of the group of isometries of $(V_\lambda,B)$ is 
\[
|I_\lambda|=\omega^{\delta}_m(q)q^{\frac{(e-1)m(m-1)}{2}}\ .
\]
\end{prop}
\begin{proof}
Whenever we have an isometry $\phi\colon V_\lambda\to V_\lambda$ then it also induces an isometry of $\F_q^m\cong \pi_1(V_\lambda)=V_\lambda/tV_\lambda$ with respect to $Q'$ where $Q'$ is the quadratic form defined in Theorem \ref{thm:same-size-block}. This induces a group homomorphism $\pi\colon I_\lambda\to O_m(\F_q,Q')$. By Proposition \ref{prop:bijection-general-nilpotent} (see also Remark \ref{remark:functor_full}) $\pi$ is onto, so we are reduced to showing that $\ker(\pi)$ has cardinality $q^{\frac{(e-1)m(m-1)}{2}}$. 

We proceed by induction on $m$. If $m=1$ then Lemma \ref{lem:intertwine} shows that $\pi$ is injective since the multiplication by $-1$ does not induce the identity on $V_\lambda/tV_\lambda$. Now let $m>1$. By Theorem \ref{thm:same-size-block} there is an $\F_q[t]/(t^e)$-basis $v_1,\dots,v_m$ of $V_\lambda$ such that $B(t^jv_i,t^kv_s)=a_i\delta_{i,s}\delta_{j,e-1-k}$ for some $a_1,\dots,a_m\in\F_q^*$. Let $y_1\in V_\lambda$ be arbitrary and put $U_1$ (resp.\ $U'_1$) for the $\F_q[t]$-submodule of $V_\lambda$ generated by $v_1$ (resp.\ by $v_1+ty_1$). Note that both $U_1$ and $U'_1$ are quadratic $\F_q[t]$-modules with underlying module isomorphic to $\F_q[t]/(t^e)$. Moreover, the $1$-dimensional quadratic spaces $U_1/tU_1$ and $U'_1/tU'_1$ over $\F_q$ are also isomorphic since the matrix of the quadratic form is just $a_1$ in both cases. Hence by Theorem \ref{thm:same-size-block} we have an $\F_q[t]$-linear isometry $\phi_1\colon U_1\to U'_1$ and using again Theorem \ref{thm:same-size-block} we also have an $\F_q[t]$-linear isometry between $U_1^\perp$ and ${U'_1}^\perp$ (that is the identity mod $t$). These two give rise to an element in $\ker(\pi)$. Note that $\phi_1(v_1)\in U'_1$ is uniquely determined (using Lemma \ref{lem:intertwine}), so it may or may not be equal to $v_1+ty_1$. We deduce that the orbit of $v_1$ under $\ker(\pi)$ has a unique element in each $\F_q[t]$-submodule of the form $\F_q[t](v_1+ty)$. Now there are $|tV_\lambda|=q^{(e-1)m}$ possible choices for $ty_1$ and we count each submodule $q^{e-1}$-times, so the orbit of $v_1$ under the action of $\ker(\pi)$ has size $q^{(e-1)(m-1)}$ and the statement follows by induction on $m$ by passing to the orthogonal complement $U_1^\perp$.
\end{proof}

Now we turn to the case of a general partition $\lambda=[e_1^{m_1},\dots,e_l^{m_l}]$ with label $(\delta_1,\dots,\delta_l)\in \{\pm1\}^l$. Let $(V_\lambda,B)$ be a quadratic $\F_q[t]$-module with secondary labeling $(\delta_1,\dots,\delta_l)$. Note that since the orthogonal direct sum decomposition $V_\lambda=U_1\oplus\dots\oplus U_l$ provided by Proposition \ref{prop:secondary_orthogonal_direct_sum} is not unique, the group of isometries of $(V_\lambda,B)$ is not simply the direct product of the group of isometries of the subspaces $U_j$ ($j=1,\dots,l$).

\begin{theorem}\label{thm:centralizer}
The cardinality of the group of isometries of $(V_\lambda,B)$ is given by the formula
\[
|I_\lambda|=\prod_{j=1}^l\left(\omega^{\delta_j}_{m_j}(q)q^{\frac{(e_j-1)m_j(m_j-1)}{2}}\prod_{i=j+1}^lq^{e_im_im_j}\right)\ .\]
\end{theorem}
\begin{proof}
By Proposition \ref{prop:secondary_orthogonal_direct_sum} we may write $V_\lambda$ in a non-unique way as an orthogonal direct sum of quadratic $\F_q[t]$-submodules with underlying $\F_q[t]$-module $U_j=\left(\F_q[t]/(t^{e_j})\right)^{m_j}$ ($j=1,\dots,l$). By Proposition \ref{prop:homogeneous} the stabilizer of this direct sum decomposition in $I_\lambda$ has cardinality
\begin{align}\label{eq:stab_direct_decomp}
\prod_{j=1}^l \left(\omega^{\delta_j}_{m_j}(q)q^{\frac{(e_j-1)m_j(m_j-1)}{2}}\right)\ .
\end{align}
Hence it remains to evaluate the size of the orbit of such an orthogonal direct sum decomposition, ie.\ to count how many ways $V_\lambda$ can be written as an orthogonal direct sum $V_\lambda=\bigoplus_{j=1}^lU_j$ of $\F_q[t]$-submodules. We claim that this size is
\begin{align}\label{eq:orbit_direct_decomp}
\prod_{j=1}^l\prod_{i=j+1}^lq^{e_im_im_j}=\prod_{1\leq j<i\leq l}q^{e_im_im_j}\ .
\end{align}
We prove this by induction on $l$. At first we compute the size of the orbit of the largest block $U_1$ under the action of $I_\lambda$. Picking a complement $W_1$ (as an $\F_q$-subspace) of the subspace $\ker(t^{e_1-1}\colon V_\lambda\to V_\lambda)$ the $\F_q[t]$-submodule $U'_1=\F_q[t]W_1$ generated by $W_1$ is isomorphic to $(\F_q[t]/(t^{e_1}))^{m_1}$ and we count $U'_1$ this way as many times as we can choose an $\F_q$-subspace complement of $\ker(t^{e_1-1}\colon U'_1\to U'_1)$ in $U'_1$. Therefore the orbit of the largest block has  cardinality
\[
\frac{q^{m_1(n-m_1)}}{q^{m^2_1(e_1-1)}}=q^{m_1\sum_{j=2}^le_jm_j}.
\]

Once the largest block is fixed, so is its orthogonal complement. By induction this orthogonal complement has 
\[
\prod_{j=2}^{l} \prod_{i=j+1}^lq^{e_im_im_j}
\]
decompositions of orthogonal direct sums of $\F_q[t]$-submodules of the form $\left(\F_q[t]/(t^{e_j})\right)^{m_j}$ ($j=2,\dots,l$) since leaving out the largest block the partition reads $[e_2^{m_2},\dots,e_l^{m_l}]$. The result follows by the orbit-stabilizer lemma multiplying \eqref{eq:stab_direct_decomp} and \eqref{eq:orbit_direct_decomp}. 
\end{proof}

Now we turn to the case of general irreducible polynomial $f\in \F_q[t]$ of degree $d$. First we need to compare the secondary labels.

\begin{prop}\label{prop:compare_sign_gen}
Let $f\in \F_q[t]$ be a monic irreducible polynomial of degree $d$, \(V=\big(\F_q[t]/(f^e)\big)^m\) and let \(Q\) be such that 
\(( V,Q)\) is a quadratic \(\F_q[t]\) module. If \(Q'\) is the associated quadratic form on \(\F_{q^d}^m\simeq V/fV\) then we have 
\[
\left(\frac{Q}{\F_q}\right)=(-1)^{(d+1)em}\left(\frac{-1}{\F_{q^d}}\right)^{me(e-1)/2}\left(\frac{Q'}{\F_{q^d}}\right)^{e}\ .
\]
\end{prop}
\begin{proof}
Let $\widetilde{Q}$ be the $\F_{q^d}$-bilinear quadratic form on $V$ corresponding to $Q$ via Lemma \ref{lem:trace_induces_bijection}. Then by Corollary \ref{cor:Q_vs_Q'} we have $\det\widetilde{Q}=(-1)^{me(e-1)/2}(\det Q')^{e}$. The statement follows from Lemma \ref{lem:compare_sign_1dim} noting that we may assume without loss of generality that the matrix of $Q'$ is diagonal, ie.\ $V$ is a direct sum of $1$-dimensional quadratic spaces over $\F_{q^d}$ (forgetting the $\F_q[t]$-module structure, only treating $V$ as a quadratic space over $\F_{q^d}$).
\end{proof}

\begin{proof}[Proof of Theorem \ref{thm:secondary}]
Part $(1)$ is a combination of Theorem \ref{thm:full-descript-quad-modules} and Proposition \ref{prop:compare_sign_gen}. For part $(2)$ note that the group $O^\varepsilon_n(q)$ acts by conjugation transitively on the set of $Q$-symmetric matrices with characteristic polynomial $f^{n/d}$ corresponding to the labeled partition $(\lambda,\delta)$ using Theorem \ref{thm:full-descript-quad-modules} again. The stabilizer of a given matrix in this orbit has cardinality
\[
\prod_{j=1}^l\left(\omega^{\delta_j}_{m_j}(q^d)q^{d\frac{(e_j-1)m_j(m_j-1)}{2}}\prod_{i=j+1}^lq^{de_im_im_j}\right)
\]
by Theorem \ref{thm:centralizer} and Lemma \ref{lem:trace_induces_bijection}.
\end{proof}






\bibliographystyle{abbrv}
\bibliography{ref}
\end{document}